\documentclass{biometrika}

\usepackage{amsmath,amssymb}
\usepackage{tikz}
\usepackage{newtxtext}
\usepackage[subscriptcorrection]{newtxmath}

\makeatletter
\def\ps@plain{%
  \firstpage{\thepage}%
  \let\@mkboth\@gobbletwo
  \let\@oddhead\@empty
  \let\@evenhead\@empty
  \def\@oddfoot{\reset@font\hfil\thepage\hfil}%
  \let\@evenfoot\@oddfoot
}
\makeatother

\newcommand{\R}{\mathbb{R}}
\newcommand{\E}{\mathsf{E}}
\newcommand{\Var}{\operatorname{var}}
\newcommand{\Cov}{\operatorname{cov}}

\newcommand{\Nf}{\mathsf{N}}
\newcommand{\Rf}{\mathsf{R}}
\newcommand{\Vf}{\mathsf{V}}
\newcommand{\Ff}{\mathsf{F}}
\newcommand{\DKL}{\mathsf{D}_{\mathrm{KL}}}

\begin{document}

\jname{}
\jyear{}
\jvol{}
\jnum{}
\cyear{}

\title{Generalized variance and optimal prediction}

\author{P. ALCORTA}
\affil{Department of Quantitative Methods, University of the Basque Country (EHU),\\ Avenida Lehendakari Agirre 83, Bilbao, 48015, Spain
\email{peio.alcorta@ehu.eus}}

\maketitle

\begin{abstract}
Generalized variance is the product of successive affine prediction error variances. We introduce an affine-equivariant analogue based on conditional means. Its ratio to generalized variance determines the gain in optimal expected logarithmic score from nonlinear prediction in conditionally Gaussian working models. This gain is the part of the negentropy accounted for by nonlinear prediction. In two or more dimensions, the gain vanishes exactly for elliptically symmetric laws. Under completely random dropout, the same ratio is the sharp lower bound, over all coordinate systems and dropout designs, on the generalized-variance efficiency of the Gaussian maximum likelihood estimator of the mean. Efficiency and local robustness are dual: for each linear combination of the mean, the relative efficiency loss equals the worst squared standardized local bias under departures towards missingness at random normalized to unit Fisher information.
\end{abstract}


\section{Introduction}
The generalized variance of a random vector $X\in\R^d$, the determinant of its covariance matrix, is a classical measure of multivariate dispersion \citep{Wilks}. For any ordering of the coordinates, its $d$th root, $\Vf(X)$, is the geometric mean of the error variances of the best affine predictors of each coordinate from its predecessors \citep{Pourahmadi}. How much can these errors be reduced by replacing affine predictors with conditional means, the optimal predictors under squared-error loss? The answer also matters for Gaussian likelihood inference with missing data, where reliance on affine prediction can cost both efficiency and robustness.

Unlike $\Vf(X)$, the geometric mean of the error variances of the optimal predictors, $\Rf(X)$, may depend on the ordering of the coordinates. We show that its infimum $\Rf_*(X)$ over orthogonal frames has the same affine equivariance as $\Vf$. For nonsingular covariance, $\Lambda(X)=\{\Rf_*(X)/\Vf(X)\}^d$ is thus affine invariant, and $1-\Lambda(X)$ is the supremum, over these frames, of the relative reduction in the product of prediction error variances when optimal rather than affine predictors are used.

This improvement also has an information-theoretic interpretation: in conditionally Gaussian working models, $-2^{-1}\log\Lambda(X)$ is the gain in optimal expected logarithmic score from allowing nonlinear rather than affine conditional means. For distributions with finite differential entropy, this gain is the part of the negentropy accounted for by nonlinear prediction. The gain vanishes exactly for elliptically symmetric laws when $d\geq2$.

The same invariant governs the efficiency of Gaussian likelihood inference with missing data. Under completely random dropout, the Gaussian maximum likelihood estimator of the mean remains consistent without normality but may lose efficiency. We measure efficiency by the ratio of the asymptotic generalized variances under efficient and Gaussian estimation. The infimum of this ratio over all coordinate systems and dropout designs is $\Lambda(X)$. The log-score gain is thus precisely the worst-case logarithmic inflation in the volume of asymptotic confidence ellipsoids relative to efficient estimation.

Efficiency and local robustness are dual. For each linear combination of the mean, the relative efficiency loss equals the worst squared local bias divided by the estimator's asymptotic variance, over departures towards missingness at random normalized to unit Fisher information. This common value is at most $1-\Lambda(X)$. Moreover, for any design involving dropout, elliptical symmetry rather than normality characterizes both efficiency and the absence of local bias in every coordinate system.

A question about generalized variance thus leads to an exact quantitative link between prediction, efficiency and robustness.

\section{Optimal prediction and affine equivariance}
\label{sec:main}

For any $d$-vector $\xi=(\xi_1,\ldots,\xi_d)$, write $\xi_{<i}=(\xi_1,\ldots,\xi_{i-1})$. If $\xi$ is random, conditioning on $\xi_{<1}$ is understood as conditioning on the trivial
$\sigma$-field. If, in addition, $\xi$ has finite second moments, denote by
$\Vf(\xi)=[\det\{\Cov(\xi)\}]^{1/d}$ the $d$th root of its generalized variance.

Let $X=(X_1,\ldots,X_d)$ be an $\R^d$-valued random vector with finite second moments, and let $\varepsilon_i(X)=X_i-\E(X_i\mid X_{<i})$ denote the innovation, or prediction error, for $X_i$ from its predecessors using the optimal predictor under squared-error loss, namely the conditional mean. The corresponding minimum prediction error variances are
$r_i(X)=\E\{\varepsilon_i(X)^2\}=\E\{\Var(X_i\mid X_{<i})\}$.

Now restrict the predictor of $X_i$ to affine functions of $X_{<i}$, and write $\tilde\varepsilon_i(X)$ and
$\tilde r_i(X)$ for the optimal affine prediction error and its variance, respectively. Restricting the predictor further to constants gives the minimum error variance $\Var(X_i)$. These nested predictor classes give
$r_i(X)\leq\tilde r_i(X)\leq\Var(X_i)$.

Write $\varepsilon(X)=(\varepsilon_1(X),\ldots, \varepsilon_d(X))$ for the vector of innovations. We define $\Rf(X)=\Vf\{\varepsilon(X)\}$. Since $\E\{\varepsilon_i(X)\mid X_{<i}\}=0$ and $\varepsilon_j(X)$ is $\sigma(X_{<i})$-measurable for $j<i$, the innovations are pairwise uncorrelated, so $\Cov\{\varepsilon(X)\}=\operatorname{diag} \{r_1(X),\ldots,r_d(X)\}$. The vector $\tilde\varepsilon(X)=(\tilde\varepsilon_1(X),\ldots,\tilde\varepsilon_d(X))$ satisfies $\tilde\varepsilon(X)=L\{X-\E(X)\}$ for some unit lower-triangular matrix $L$. Hence $\Vf\{\tilde\varepsilon(X)\}=\Vf(X)$. The affine prediction errors $\tilde\varepsilon_i(X)$ are also pairwise uncorrelated. Therefore, \begin{equation}\label{eq:cholesky} \Rf(X)=\Bigl\{\prod_{i=1}^d r_i(X)\Bigr\}^{1/d} \leq\Bigl\{\prod_{i=1}^d\tilde r_i(X)\Bigr\}^{1/d} =\Vf(X).
\end{equation}

The measure $\Vf$ is invariant under orthogonal changes of coordinates: $\Vf(QX)=\Vf(X)$ for every orthogonal $Q$. By contrast, even permuting the coordinates can change $\Rf$ by an arbitrarily large factor, as the following example shows.

\begin{example}\label{ex:order} 
Let $\zeta_1,\zeta_2$ be independent standard Gaussian variables and let $X_\tau=(\zeta_1,\zeta_1^2+\tau\zeta_2)$, with $\tau>0$. Then $r_1(X_\tau)=1$ and $r_2(X_\tau)=\tau^2$, so $\Rf(X_\tau)=\tau$. Let $\Pi$ be the permutation matrix swapping the coordinates, so that $\Pi X_\tau=(\zeta_1^2+\tau\zeta_2,\zeta_1)$. Then $r_1(\Pi X_\tau)=2+\tau^2$. Since $\zeta_1$ is symmetric and independent of $\zeta_2$, we have $\E(\zeta_1\mid\zeta_1^2,\zeta_2)=0$, and by iterated conditioning we obtain $\E(\zeta_1\mid\zeta_1^2+\tau\zeta_2) =\E\{\E(\zeta_1\mid\zeta_1^2,\zeta_2)\mid \zeta_1^2+\tau\zeta_2\}=0$ and $r_2(\Pi X_\tau)=1$. Hence $\Rf(\Pi X_\tau)=(2+\tau^2)^{1/2}=\Vf(X_\tau)$, as $\Cov(X_\tau)=\operatorname{diag}(1,2+\tau^2)$. Thus $\Rf(\Pi X_\tau)/\Rf(X_\tau)\to\infty$ as $\tau\downarrow0$.
\end{example}

To remove this dependence on the coordinates, we define
\begin{equation}\label{eq:defRstar}
\Rf_*(X)=\inf_{Q\in\mathrm{O}(d)}\Rf(QX),
\end{equation}
where $\mathrm{O}(d)$ is the group of $d\times d$ orthogonal matrices. By \eqref{eq:defRstar} and \eqref{eq:cholesky},
$\Rf_*(X)\leq\Rf(X)\leq\Vf(X)$.
For nonsingular $\Cov(X)$, define
$\Lambda(X)=\{\Rf_*(X)/\Vf(X)\}^d$.
By \eqref{eq:cholesky} and orthogonal invariance of $\Vf$, we have $\prod_{i=1}^d\tilde r_i(QX)=\Vf(X)^d$ for all $Q\in\mathrm{O}(d)$, so
\begin{equation}\label{eq:Lambda-mse}
\Lambda(X)=\inf_{Q\in\mathrm{O}(d)}
\prod_{i=1}^d\frac{r_i(QX)}{\tilde r_i(QX)}.
\end{equation}
Equivalently, $1-\Lambda(X)$ is the supremum, over orthogonal frames, of the relative reduction in the product of prediction error variances obtained by replacing affine predictors with conditional means. We next consider the larger group
$\mathcal A_d=\{A\in\R^{d\times d}:|\det(A)|=1\}$
of volume-preserving linear transformations of $\R^d$.

\begin{proposition}\label{prop:representation}
Let $X$ be an $\R^d$-valued random vector with
finite second moments. Then
\[
\Rf_*(X)=\inf_{A\in\mathcal A_d}
d^{-1}\sum_{i=1}^d r_i(AX),\qquad
\Vf(X)=\inf_{A\in\mathcal A_d}
d^{-1}\sum_{i=1}^d\tilde r_i(AX).
\]
For every nonsingular $B\in\R^{d\times d}$
and $b\in\R^d$,
$\Ff(BX+b)=|\det(B)|^{2/d}\Ff(X)$
for $\Ff=\Rf_*,\Vf$.
\end{proposition}

Thus $\Rf_*$ and $\Vf$ have parallel variational representations, differing only in the class of predictors. For $\Rf_*$, minimizing the geometric mean of prediction error variances over $\mathrm{O}(d)$ is equivalent to minimizing their arithmetic mean over $\mathcal A_d$. It follows that $\Rf_*$ shares the affine equivariance of $\Vf$. Hence $\Lambda$ is affine invariant: $\Lambda(BX+b)=\Lambda(X)$ for every nonsingular $B$ and every $b$.

To interpret $\Lambda(X)$ in terms of the expected logarithmic score $\E\{\log g(X)\}$ of a working density $g$, let $\phi$ denote the standard Gaussian density and let $\mathcal G$ be the class of densities of the form
\[
 g(x)=\prod_{i=1}^d\sigma_i^{-1}
 \phi[\sigma_i^{-1}\{y_i-m_i(y_{<i})\}],
\]
where $y=Qx$ for some $Q\in\mathrm{O}(d)$, $m_i:\R^{i-1}\to\R$ are Borel measurable, and $\sigma_i>0$. Equivalently, $X$ has a density in $\mathcal G$ if and only if, for some $Q\in\mathrm{O}(d)$, $Y=QX$ admits the representation $Y_i=m_i(Y_{<i})+\sigma_i \zeta_i$, $i=1,\ldots,d$, where the $\zeta_i$ are
independent standard Gaussian variables. Thus $\mathcal G$ allows nonlinear conditional means with constant conditional variances. The subclass $\mathcal G_{\mathrm{aff}}$
with affine $m_i$ is the class of Gaussian densities. For nonsingular $\Cov(X)$, we define the log-score gain over
affine prediction as $\sup_{g\in\mathcal G}\E\{\log g(X)\}
-\sup_{g\in\mathcal G_{\mathrm{aff}}}\E\{\log g(X)\}$. Throughout, we use the convention $\log 0=-\infty$.

\begin{proposition}\label{prop:logscore}
Let $X$ be an $\R^d$-valued random vector with
finite second moments. Then
\[
 \sup_{g\in\mathcal G}\E\{\log g(X)\}
 =-\frac{d}{2}\log\{2\pi e\Rf_*(X)\},\qquad
 \sup_{g\in\mathcal G_{\mathrm{aff}}}\E\{\log g(X)\}
 =-\frac{d}{2}\log\{2\pi e\Vf(X)\}.
\]
For nonsingular $\Cov(X)$, the log-score gain over affine prediction is therefore $-2^{-1}\log\Lambda(X)$.
\end{proposition}

For an $\R^d$-valued random vector $X$ with density $f$ and finite second moments, denote by $h(X)=-\E\{\log f(X)\}$ and $\Nf(X)=(2\pi e)^{-1}\exp\{2h(X)/d\}$ its differential entropy and entropy power, respectively. Write $\DKL$ for Kullback--Leibler divergence and $\phi_X$ for the Gaussian density with the same mean and covariance as $X$, so that $\DKL(f\Vert\phi_X)$ is the negentropy of $X$.

\begin{corollary}\label{cor:entropy}
Let $X$ have density $f$ and finite second moments. Then
\begin{equation}\label{eq:sandwich}
\Nf(X)\leq\Rf_*(X)\leq\Vf(X).
\end{equation}
If $h(X)$ is finite, then $\inf_{g\in\mathcal G}\DKL(f\Vert g)=(d/2)\log\{\Rf_*(X)/\Nf(X)\}$, and the negentropy of $X$ decomposes into the log-score gain over affine prediction and the divergence from $\mathcal G$:
\[
\DKL(f\Vert\phi_X)=\frac d2\log\frac{\Vf(X)}{\Nf(X)}
=-\frac12\log\Lambda(X)+\inf_{g\in\mathcal G}\DKL(f\Vert g).
\]
\end{corollary}

\begin{remark}\label{rem:sharp} 
The density of $X_\tau$ in Example~\ref{ex:order} belongs to $\mathcal G$, so its divergence from $\mathcal G$ vanishes. Since $h(X_\tau)=\log(2\pi e\tau)$, Corollary~\ref{cor:entropy} gives $\Rf_*(X_\tau)=\Nf(X_\tau)=\tau$, and the entire negentropy equals the log-score gain. The latter is unbounded, since $\Lambda(X_\tau)=\tau^2/(2+\tau^2)\to0$ as $\tau\downarrow0$. 
\end{remark}

\section{Elliptical symmetry}\label{sec:ellip}

An $\R^d$-valued random vector $X$ is elliptically symmetric if it admits a representation $X=b+AS$, where $b\in\R^d$, $A\in\R^{d\times d}$ and $S$ is spherically symmetric, that is, $QS$ has the same distribution as $S$ for every $Q\in\mathrm{O}(d)$. For $d\geq2$, spherical symmetry of a random vector $X$ with finite second moments is characterized by the condition $\E(v^\top X\mid u^\top X)=0$ for all orthonormal pairs $u,v$ \citep{NimmoSmith,Eaton}. This yields the following characterization.

\begin{theorem}\label{thm:elliptic}
Let $X$ be an $\R^d$-valued random vector with finite second moments, where $d\geq2$. If $\Cov(X)$ is nonsingular, then $\Rf_*(X)=\Vf(X)$, or equivalently $\Lambda(X)=1$, if and only if $X$ is elliptically symmetric. If $\Cov(X)$ is singular, then $\Rf_*(X)=\Vf(X)=0$.
\end{theorem}

Henceforth, assume $d\geq2$ and nonsingular $\Cov(X)$. By Theorem~\ref{thm:elliptic}, \eqref{eq:Lambda-mse} and affine invariance, $X$ is elliptically symmetric if and only if, in every coordinate system, each coordinate has an affine conditional mean given its predecessors, that is, $r_i(BX)=\tilde r_i(BX)$ for all $i$ and nonsingular $B$.

Let $Z=\{\Cov(X)\}^{-1/2}\{X-\E(X)\}$ be the standardized version of $X$. For $Q\in\mathrm{O}(d)$, put $Y=QZ$. Since $\Cov(Y)=I$, we have $\tilde r_i(Y)=1$ and, by the law of total variance, $r_i(Y)=1-\eta_i^2(Q)$, where
$\eta_i^2(Q)=\Var\{\E(Y_i\mid Y_{<i})\}$ is the squared correlation ratio of $Y_i$ given $Y_{<i}$. As $\eta_1^2(Q)=0$, affine invariance of $\Lambda$ and \eqref{eq:Lambda-mse} give
\[
\Lambda(X)=\inf_{Q\in\mathrm{O}(d)}
\prod_{i=2}^d\{1-\eta_i^2(Q)\}.
\]
Taking $u^\top$ and $v^\top$ as the first two rows of $Q$, we have $\eta_2^2(Q)=\Var\{\E(v^\top Z\mid u^\top Z)\}$. Hence
\[
1-\Lambda(X)\geq\sup_{u,v}\Var\{\E(v^\top Z\mid u^\top Z)\},
\] 
where the supremum is over orthonormal pairs $u,v$, with equality when $d=2$. That is, $1-\Lambda(X)$ bounds the relative improvement of optimal over affine prediction when one of two uncorrelated linear combinations is predicted from the other. The right-hand side is the supremum of the projection index of \citet{DuanLi} and bounds the quadratic-regression index
of \citet{CoxSmall}, when defined. By affine invariance and \eqref{eq:Lambda-mse}, the bound $1-\Lambda(X)$ also applies when one linear combination is predicted from any others, provided all are linearly independent.

\begin{example}\label{ex:square} 
Let $X$ be uniform on $[-1/2,1/2]^2$, and let $(T,W)=Q_\theta X$, where $Q_\theta$ denotes the rotation of the coordinate axes through an angle $\theta$. By symmetry, it suffices to consider $0\leq\theta\leq\pi/4$. Let $\ell(t)$ be the length of the vertical section of the rotated square at $T=t$. Conditional on $T=t$, $W$ is uniform on the section, so $\Var(W\mid T=t)=\ell(t)^2/12$. As $T$ has density $\ell$, $r_2(Q_\theta X)=12^{-1}\int\ell(t)^3\,\mathrm{d}t$. Since $\Cov(X)=I/12$, we have $Z=\sqrt{12}X$ and hence $\eta_2^2(Q_\theta)=1-12r_2(Q_\theta X)$. Direct integration gives $\eta_2^2(Q_\theta)=2^{-1}(1-\tan\theta)^2\tan\theta$. This is maximized at $\tan\theta=1/3$, giving $1-\Lambda(X)=2/27$. Since $\Vf(X)=1/12$, we obtain $\Rf_*(X)=5\sqrt{3}/108$.

The first two panels of Fig.~\ref{fig:innovation-square} show the square in the original and optimal frames. The innovation map $Q_\theta X\mapsto\varepsilon(Q_\theta X)$ centres each vertical section of the rotated square on the horizontal axis, giving a hexagon of unit area by Steiner symmetrization, as shown in the third panel. The dashed curves in the first three panels represent the conditional means of the second coordinate given the first. The fourth panel plots the relative improvement of optimal over affine prediction, $\eta_2^2(Q_\theta)$, in polar coordinates, with the dashed circle marking its maximum, $1-\Lambda(X)$, and a marker at the optimal angle. The independence of the components of $X$ gives $\Rf(X)=\Vf(X)$, yet $\Rf_*(X)<\Vf(X)$: the improvement from nonlinear prediction can vanish in one coordinate system but not in others.

\begin{figure}[htbp]
\centering
\begin{tikzpicture}[
  scale=1.55,
  line join=round,
  outline/.style={black,line width=0.9pt},
axisline/.style={black!20,line width=0.3pt},
  reference/.style={black!70, dashed,line width=0.8pt},
  maxcircle/.style={black!50, dashed,line width=0.4pt},
  declare function={
    foldangle(\a)=min(mod(\a,90),90-mod(\a,90));
    squareloss(\a)=tan(foldangle(\a))*(1-tan(foldangle(\a)))^2/2;
  }]

\begin{scope}[shift={(-4.4,0)}]

  \draw[axisline] (-0.72,0) -- (0.72,0);
  \draw[axisline] (0,-0.72) -- (0,0.72);

  \draw[outline] (-0.5,-0.5) rectangle (0.5,0.5);

  \draw[reference] (-0.5,0) -- (0.5,0);
  
  \node[below] at (0,-0.80)
    {\small $X$};

\end{scope}

\draw[->,outline] (-3.6,0) --
  node[midway,above=2pt] {\small $Q_\theta$}
  (-3.0,0);

\begin{scope}[shift={(-2.2,0)}]

  \draw[axisline] (-0.72,0) -- (0.72,0);
  \draw[axisline] (0,-0.72) -- (0,0.72);

  \draw[outline]
    (-0.6325,-0.3162) --
    (-0.3162, 0.6325) --
    ( 0.6325, 0.3162) --
    ( 0.3162,-0.6325) -- cycle;

  \draw[reference]
    (-0.6325,-0.3162) --
    (-0.3162, 0.1054) --
    ( 0.3162,-0.1054) --
    ( 0.6325, 0.3162);

  \node[below] at (0,-0.80)
    {\small $Q_\theta X$};

\end{scope}

\draw[->,outline] (-1.4,0) --
  node[midway,above=2pt] {\small $\varepsilon$}
  (-0.8,0);

\begin{scope}

  \draw[axisline] (-0.72,0) -- (0.72,0);
  \draw[axisline] (0,-0.72) -- (0,0.72);

  \draw[outline]
    (-0.6325, 0) --
    (-0.3162, 0.5271) --
    ( 0.3162, 0.5271) --
    ( 0.6325, 0) --
    ( 0.3162,-0.5271) --
    (-0.3162,-0.5271) -- cycle;

  \draw[reference] (-0.6325,0) -- (0.6325,0);

  \node[below] at (0,-0.80)
    {\small $\varepsilon(Q_\theta X)$};

\end{scope}

\begin{scope}[shift={(2.2,0)}]

  \draw[axisline] (-0.72,0) -- (0.72,0);
  \draw[axisline] (0,-0.72) -- (0,0.72);

\draw[maxcircle] (0,0) circle (0.62);

\draw[black,line width=0.4pt]
  ({atan(1/3)}:0.57) -- ({atan(1/3)}:0.67);

  \draw[outline]
    plot[domain=0:360,samples=721,variable=\ang]
    (\ang:{0.62*27/2*squareloss(\ang)});

  \node[below] at (0,-0.80)
    {\small $\eta_2^2(Q_\theta)$};

\end{scope}

\draw[black!50, line width=0.7pt]
    (1.1,-0.70) -- (1.1,0.70);
    
\end{tikzpicture}
\caption{Rotation and innovation map at $\tan\theta=1/3$,
and polar plot of $\eta_2^2(Q_\theta)$. Dashed curves indicate the respective
conditional means. The dashed circle marks $1-\Lambda(X)$.}
\label{fig:innovation-square}
\end{figure}
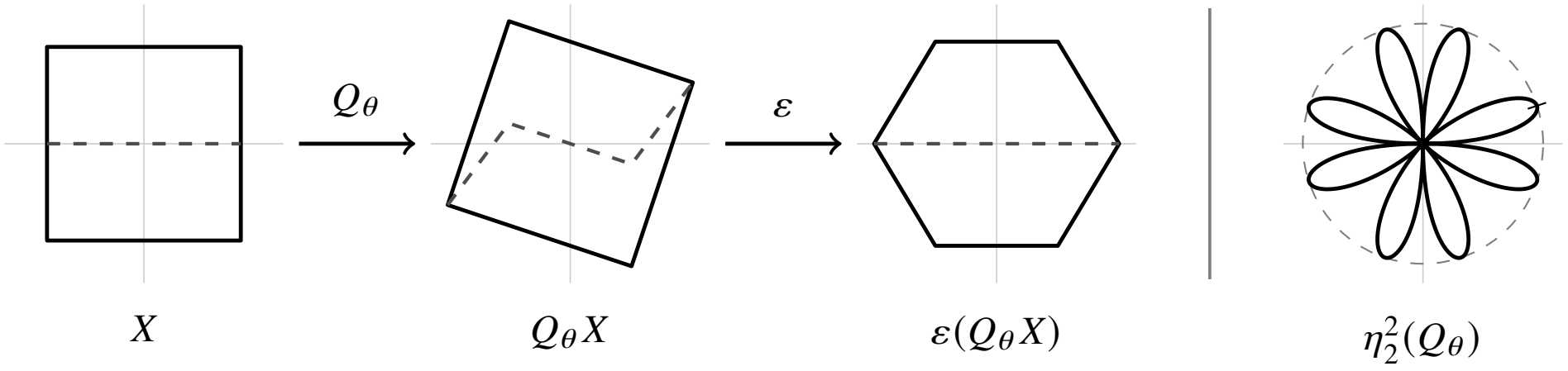
\end{example}

\section{Efficiency and robustness with missing data}
\label{sec:missing}

Write $X_{\leq i}=(X_1,\ldots,X_i)$. For each of $n$ independent copies of $(X,K)$, we observe $X_{\leq K}$, where $K\in\{1,\ldots,d\}$ is independent of $X$, as under completely random dropout in a longitudinal study. Put $\delta_i=\mathsf{1}(K\geq i)$ and $\pi_i=\E(\delta_i)$. The semiparametric model leaves the law of $X$ unrestricted; the dropout design is specified by $1=\pi_1\geq\cdots\geq\pi_d>0$.

Under a Gaussian working model, the maximum likelihood estimator $\hat\mu=(\hat\mu_1,\ldots,\hat\mu_d)$ of $\mu=\E(X)$ is given by $\hat\mu_i=\hat\alpha_i+\hat\beta_i^\top\hat\mu_{<i}$, where $\hat\alpha_i$ and $\hat\beta_i$ are the intercept and slopes of the least squares regression of $X_i$ on $X_{<i}$ among units with $K\geq i$ \citep{Anderson,LittleRubin}. Write $M_i=\E(X\mid X_{\leq i})$ and let $\tilde M_i$ be the best affine predictor of $X$ from $X_{\leq i}$, so that $M_0=\tilde M_0=\mu$ and $M_d=\tilde M_d=X$. Under the semiparametric model, an efficient estimator of $\mu$ has influence function $\psi=\sum_i\pi_i^{-1}\delta_i(M_i-M_{i-1})$, giving the efficiency bound $\Omega=\Cov(\psi)=\sum_i\pi_i^{-1}\Cov(M_i-M_{i-1})$ \citep{RobinsRotnitzky1995,Tsiatis}. Let $\tilde\psi$ be obtained by replacing $M_i$ with $\tilde M_i$ in $\psi$, and put $\tilde\Omega=\Cov(\tilde\psi)$ and $\rho=\det(\Omega)/\det(\tilde\Omega)=\{\Vf(\psi)/\Vf(\tilde\psi)\}^d$.

\begin{theorem}\label{thm:missing}
Let $X$ be an $\R^d$-valued random vector, with $d\geq2$, finite second moments and nonsingular $\Cov(X)$. Then the Gaussian maximum likelihood estimator $\hat\mu$ is asymptotically linear with influence function $\tilde\psi$, so that $n^{1/2}(\hat\mu-\mu)$ converges in distribution to $\mathcal N(0,\tilde\Omega)$, and
\begin{equation}\label{eq:loss}
\tilde\Omega-\Omega
=\sum_{i<d}(\pi_{i+1}^{-1}-\pi_i^{-1})\Cov(M_i-\tilde M_i).
\end{equation}
Hence $\hat\mu$ is efficient if and only if $M_i=\tilde M_i$ almost surely whenever $\pi_{i+1}<\pi_i$. If $\pi_d<1$, $\hat\mu$ is efficient in every coordinate system if and only if $X$ is elliptically symmetric. Moreover,
\begin{equation}\label{eq:design}
\rho\geq\prod_{i=2}^d
\left\{\pi_i+(1-\pi_i)\frac{r_i(X)}{\tilde r_i(X)}\right\},
\end{equation}
with equality if $\pi_{d-1}=1$. The infimum of $\rho$ is $\{\Rf(X)/\Vf(X)\}^d$ over dropout designs and $\Lambda(X)$ over both coordinate systems and dropout designs.
\end{theorem}

Thus $\rho$ is the generalized-variance efficiency of $\hat\mu$. At the same confidence level, the ratio of the volumes of asymptotic confidence ellipsoids based on $\hat\mu$ and on efficient estimation is $\rho^{-1/2}$. The worst-case logarithmic inflation in volume is therefore $-2^{-1}\log\Lambda(X)$, which, by Proposition~\ref{prop:logscore}, is precisely the log-score gain over affine prediction.

In Example~\ref{ex:order}, if the second coordinate is subject to dropout, $\rho=\pi_2+(1-\pi_2)\tau^2/(2+\tau^2)$, which tends to $\pi_2$, the proportion of complete cases, as $\tau\downarrow0$, whereas $\rho=1$ if the coordinates are interchanged. For a related construction, see \citet{RotnitzkyHolcroftRobins}. For the square in Example~\ref{ex:square}, $\rho=1-(1-\pi_2)\eta_2^2(Q_\theta)$, so the fourth panel of Fig.~\ref{fig:innovation-square} also describes the dependence of efficiency on orientation, with minimum $1-2(1-\pi_2)/27$ in the optimal frame.

For any nonzero $a\in\R^d$, the relative efficiency loss in estimating $a^\top\mu$ by $a^\top\hat\mu$ rather than by an efficient estimator is $1-a^\top\Omega a/(a^\top\tilde\Omega a)$. This loss also measures the sensitivity of $a^\top\hat\mu$ to local departures from completely random dropout towards missingness at random, a duality akin to that studied by \citet{CopasEguchi2005}. Perturb the conditional log odds of continuation, $\log\{\pi_{i+1}/(\pi_i-\pi_{i+1})\}$, at each stage with $\pi_{i+1}<\pi_i$ by $th_i(X_{\leq i})$, with $h_i$ bounded and measurable, leaving the law of $X$ unchanged. The case $t=0$ corresponds to completely random dropout, while $t\neq0$ allows for missingness at random. For such a perturbation, the observed-data score at $t=0$ is $s=\sum_{i<d}(\delta_{i+1}-\delta_i\pi_{i+1}/\pi_i)h_i(X_{\leq i})$. Denote by $\mathcal S$ the set of these scores as the $h_i$ range over bounded measurable functions, and by $b(s)$ the mean of the limiting distribution of $n^{1/2}(\hat\mu-\mu)$ under the local perturbation $t=n^{-1/2}$. To compare perturbation directions on a common scale, we require their Fisher information per observation at $t=0$, $\E(s^2)$, to be at most one.

\begin{proposition}\label{prop:robustness}
Under the conditions of Theorem~\ref{thm:missing}, for every
nonzero $a\in\R^d$,
\[
\sup_{s\in\mathcal S:\,\E(s^2)\leq1}
\frac{\{a^\top b(s)\}^2}{a^\top\tilde\Omega a}
=1-\frac{a^\top\Omega a}{a^\top\tilde\Omega a}
\leq1-\rho\leq1-\Lambda(X).
\]
If $\pi_{d-1}=1$, the bound $1-\rho$ is attained for some $a$.
\end{proposition}

In particular, each linear combination $a^\top\hat\mu$ is efficient under completely random dropout if and only if $a^\top b(s)=0$ for all $s\in\mathcal S$, that is, if it has no local bias under departures towards missingness at random. For positive efficiency loss, the proof shows that the limiting least favourable direction is given, up to a common scale factor, by $h_i^*(X_{\leq i})=a^\top(M_i-\tilde M_i)/\pi_{i+1}$. The numerator is the non-affine part of $\E(a^\top X\mid X_{\leq i})$. By Theorem~\ref{thm:missing} and Proposition~\ref{prop:robustness}, when only the last coordinate is subject to dropout ($\pi_{d-1}=1$), both $1-\rho$ and the largest relative efficiency loss equal $(1-\pi_d)\{1-r_d(X)/\tilde r_d(X)\}$, the proportion of missing responses times the relative reduction in prediction error variance. 

Together, these results show that, for any design involving dropout, elliptical symmetry characterizes both efficiency and the absence of local bias in every coordinate system.

\section*{Declaration of the use of generative AI and AI-assisted technologies}

During the preparation of this work the author used OpenAI's ChatGPT and Anthropic's Claude in order to assist with mathematical development and the editorial preparation of the manuscript. After using these tools the author reviewed and edited the content as necessary and takes full responsibility for the content of the publication.

\section*{Acknowledgement}

The author acknowledges financial support from the Basque Government (grant IT1927-26; Econometrics Research Group).

\appendix
\appendixone

\section*{Appendix}

\begin{proof}[of Proposition~\ref{prop:representation}] 
For square-integrable $\xi$, nonsingular lower-triangular $L=(l_{ij})$ and $c\in\R^d$, $(L\xi+c)_{<i}$ and $\xi_{<i}$ are affine functions of each other, while $(L\xi+c)_i-l_{ii}\xi_i$ is an affine function of $\xi_{<i}$, so $r_i(L\xi+c)=l_{ii}^2r_i(\xi)$ and $\tilde r_i(L\xi+c)=l_{ii}^2\tilde r_i(\xi)$. By the LQ decomposition, $\mathcal A_d$ consists of products $LQ$ with $Q\in\mathrm{O}(d)$ and $L$ lower triangular satisfying $\prod_i l_{ii}^2=1$. For fixed $Q$, the arithmetic--geometric mean inequality gives $d^{-1}\sum_i r_i(LQX)\geq\Rf(QX)$. The bound is sharp: put $a_i=r_i(QX)+\delta$ with $\delta>0$ and choose diagonal $L$ with $l_{ii}^2=(\prod_j a_j)^{1/d}/a_i$.
Then $d^{-1}\sum_i r_i(LQX)\leq(\prod_i a_i)^{1/d}
\to\Rf(QX)$ as $\delta\downarrow0$. Taking the infimum over $Q$ proves the representation of $\Rf_*$. The same argument with $\tilde r_i$ in place of $r_i$ gives that of $\Vf$, since $\prod_i\tilde r_i(QX)=\Vf(QX)^d=\Vf(X)^d$ by
\eqref{eq:cholesky} and orthogonal invariance.
 
Finally, put $t=|\det(B)|^{1/d}$ and $C=t^{-1}B$, so that $C\in\mathcal A_d$. Then $r_i\{A(BX+b)\}=t^2r_i(ACX)$, and likewise for $\tilde r_i$. Since $AC$ runs through $\mathcal A_d$ as $A$ does, we obtain the asserted transformation laws.
\end{proof}

\begin{proof}[of Proposition~\ref{prop:logscore}] 
Fix $Q\in\mathrm{O}(d)$ and put $Y=QX$. Since $\log g$ is bounded above for all $g\in\mathcal G$, its expectation $\E\{\log g(X)\}$ is well defined. For fixed $\sigma_i>0$, maximizing this quantity over the $m_i$ gives $-2^{-1}\sum_i\{\log(2\pi\sigma_i^2)+v_i/\sigma_i^2\}$, where $v_i=r_i(Y)$ when the $m_i$ range over measurable predictors and $v_i=\tilde r_i(Y)$ when they range over affine predictors. Since $\inf_{s>0}(\log s+v/s)=1+\log v$ for $v\geq0$, the respective suprema for fixed $Q$ are $-(d/2)\log\{2\pi e\Rf(Y)\}$ and $-(d/2)\log\{2\pi e\Vf(X)\}$. Taking the suprema over $Q$ proves the first two assertions.
The third follows by subtraction.
\end{proof}

\begin{proof}[of Corollary~\ref{cor:entropy}]
Since $X$ has a density and is square-integrable, $\Cov(X)$ is nonsingular. As $\phi_X$ has the mean and covariance of $X$, and $\log\phi_X$ is quadratic,
$\E\{\log\phi_X(X)\}=\int\phi_X(x)\log\phi_X(x)\,\mathrm{d}x$. By the Gaussian entropy formula, this equals $-(d/2)\log\{2\pi e\Vf(X)\}$.
Since $\DKL(f\Vert\phi_X)\geq 0$, we have $h(X)\leq(d/2)\log\{2\pi e\Vf(X)\}<\infty$. For $h(X)>-\infty$, the definition of $\DKL(f\Vert\phi_X)$ yields the first equality in the decomposition. By Proposition~\ref{prop:logscore},
$0\leq\inf_{g\in\mathcal G}\DKL(f\Vert g)
=(d/2)\log\{\Rf_*(X)/\Nf(X)\}$, giving the second equality and, with $\Rf_*(X)\leq\Vf(X)$, yielding \eqref{eq:sandwich}. If $h(X)=-\infty$, then $\Nf(X)=0$, so \eqref{eq:sandwich} still holds.
\end{proof}

\begin{proof}[of Theorem~\ref{thm:elliptic}]
If $\Cov(X)$ is singular, then $\Vf(X)=0$, so $0\leq\Rf_*(X)\leq\Vf(X)$ gives $\Rf_*(X)=0$. Otherwise, let $Z=\{\Cov(X)\}^{-1/2}\{X-\E(X)\}$. By affine invariance, $\Lambda(X)=\Lambda(Z)$. Moreover, $X$ is elliptically symmetric if and only if $Z$ is spherically symmetric. Thus it suffices to show that $\Lambda(Z)=1$ if and only if $Z$ is spherically symmetric. Since $\E(QZ)=0$ and $\Cov(QZ)=I$ for every $Q\in\mathrm{O}(d)$, we have $\tilde r_i(QZ)=1$. By \eqref{eq:Lambda-mse}, total variance and iterated expectations, $\Lambda(Z)=1$ if and only if $\E\{(QZ)_i\mid(QZ)_{<i}\}=0$ for all $i$ and $Q$. Spherical symmetry implies this by reflecting $(QZ)_i$. Conversely, taking $i=2$ yields $\E(v^\top Z\mid u^\top Z)=0$ for all orthonormal $u,v$. Hence $Z$ is spherically symmetric by the characterization in \S\,\ref{sec:ellip}.
\end{proof}

\begin{proof}[of Theorem~\ref{thm:missing}]
If $Y=LX+b$ with $L$ nonsingular and lower triangular, then $Y_{\leq i}$ and $X_{\leq i}$ are affine functions of each other for every $i$. Consequently, $\hat\mu$, $M_i$ and $\tilde M_i$ transform as $X$ does, $\psi$ and $\tilde\psi$ are multiplied by $L$, and $\rho$ and $r_i(X)/\tilde r_i(X)$ are unchanged. By the Cholesky decomposition of $\Cov(X)$, we can choose $L$ and $b$ so that $\E(Y)=0$ and $\Cov(Y)=I$. Since the assertions of the theorem are preserved under such transformations, it suffices to prove them when $\E(X)=0$ and $\Cov(X)=I$. Then the best affine predictor of $X_i$ from $X_{<i}$ is zero, so $\tilde r_i(X)=1$. Moreover, $\tilde M_i$ is obtained from $X$ by setting its last $d-i$ coordinates to zero, $\tilde\psi$ has components $\pi_i^{-1}\delta_iX_i$, and $\tilde\Omega=\operatorname{diag}(\pi_1^{-1},\ldots,\pi_d^{-1})$. Let $\bar X^{(i)}$ be the sample mean of $X_{\leq i}$ among units with $K\geq i$. Since $\hat\alpha_i=\bar X_i^{(i)}-\hat\beta_i^\top\bar X_{<i}^{(i)}$, we can write $\hat\mu_i=\bar X_i^{(i)}+\hat\beta_i^\top(\hat\mu_{<i}-\bar X_{<i}^{(i)})$. As $K$ is independent of $X$, we have $\hat\beta_i=o_p(1)$ by the law of large numbers and $\bar X^{(i)}=O_p(n^{-1/2})$ by the central limit theorem. Hence, by induction, $\hat\mu_i=\bar X_i^{(i)}+o_p(n^{-1/2})$. Thus $\hat\mu_i$ has influence function $\pi_i^{-1}\delta_iX_i$, the $i$th component of $\tilde\psi$. The central limit theorem gives the asserted asymptotic normality.

Put $\Delta_i=\delta_{i+1}/\pi_{i+1}-\delta_i/\pi_i$ and $c_i=\pi_{i+1}^{-1}-\pi_i^{-1}$ for $i<d$. Since $\delta_i\delta_j=\delta_{\max(i,j)}$, we have $\E(\Delta_i\mid X)=0$, $\E(\Delta_i^2\mid X)=c_i$ and $\E(\Delta_i\Delta_j\mid X)=0$ for $i\neq j$. Rearranging the sums gives $\psi=X+\sum_{i<d}\Delta_i(X-M_i)$ and $\tilde\psi=X+\sum_{i<d}\Delta_i(X-\tilde M_i)$, so that $\tilde\psi-\psi=\sum_{i<d}\Delta_i(M_i-\tilde M_i)$. As $\E(\psi\Delta_i\mid X)=c_i(X-M_i)$, we have $\E(\psi\Delta_i\mid X_{\leq i})=0$. Hence $\Cov(\psi,\tilde\psi-\psi)=0$ and $\tilde\Omega=\Omega+\Cov(\tilde\psi-\psi)$, from which \eqref{eq:loss} and the efficiency criterion follow.

As noted in \S\,\ref{sec:ellip}, elliptically symmetric distributions have affine conditional means in every coordinate system, so $M_i=\tilde M_i$ almost surely and $\tilde\Omega=\Omega$. Conversely, suppose that $\pi_d<1$ and $\hat\mu$ is efficient in every coordinate system. Choose $k<d$ with $\pi_{k+1}<\pi_k$, and fix $Q\in\mathrm{O}(d)$ with first row $u^\top$ and last row $v^\top$. The efficiency criterion for $QX$ gives $\E\{v^\top X\mid(QX)_{\leq k}\}=0$, and iterated conditioning gives $\E(v^\top X\mid u^\top X)=0$. Thus $X$ is spherically, hence elliptically, symmetric by the characterization in \S\,\ref{sec:ellip}.

Put $D_i=M_i-M_{i-1}$, whose first $i-1$ coordinates are zero and whose $i$th is $\varepsilon_i(X)$. As the $D_i$ are uncorrelated and sum to $X$, we have $\Omega=I+\sum_i(\pi_i^{-1}-1)\Cov(D_i)\geq I+(\pi_\ell^{-1}-1)\Cov(D_\ell)$ for each $\ell$. If $w\in\R^d$ has $w_\ell=1$ and $w_j=0$ for $j>\ell$, then $w^\top D_\ell=\varepsilon_\ell(X)$, so $w^\top\Omega w\geq\|w\|^2+(\pi_\ell^{-1}-1)r_\ell(X)$. Minimizing both sides over such $w$ gives $\tilde r_\ell(\psi)\geq1+(\pi_\ell^{-1}-1)r_\ell(X)$. As $\tilde r_1(\psi)=\pi_1=1$ and $\rho=\prod_\ell\pi_\ell\tilde r_\ell(\psi)$ by \eqref{eq:cholesky}, we obtain \eqref{eq:design}, with equality if $\pi_{d-1}=1$, when $\Omega$ is diagonal. In particular, $\rho\geq\prod_\ell r_\ell(X)=\{\Rf(X)/\Vf(X)\}^d$. Since $\pi_\ell\tilde r_\ell(\psi)\leq\pi_\ell\Omega_{\ell\ell}=\sum_{i\leq\ell}(\pi_\ell/\pi_i)\Var\{(D_i)_\ell\}\to r_\ell(X)$ as $\pi_\ell/\pi_{\ell-1}\to0$ for all $\ell\geq2$, this lower bound is the infimum of $\rho$ over dropout designs. By \eqref{eq:Lambda-mse} and affine invariance, the infimum of $\{\Rf(BX)/\Vf(BX)\}^d$ over nonsingular $B$ is $\Lambda(X)$.
\end{proof}

\begin{proof}[of Proposition~\ref{prop:robustness}]
As the $h_i$ are bounded, a Taylor expansion shows that the loglikelihood ratio between $t=n^{-1/2}$ and $t=0$ is $n^{-1/2}\sum_{j=1}^n s_j-2^{-1}\E(s^2)+o_p(1)$, where subscripts $j$ index units. By Theorem~\ref{thm:missing}, $\hat\mu$ has influence function $\tilde\psi$, so the central limit theorem and Le Cam's third lemma give $b(s)=\E(\tilde\psi s)$. With $\Delta_i$ as in the preceding proof, we have $s=\sum_{i<d}\pi_{i+1}\Delta_ih_i(X_{\leq i})$ and $\E(\psi\Delta_i\mid X_{\leq i})=0$. Hence $\E(\psi s)=0$ and $a^\top b(s)=\E(Us)$ with $U=a^\top(\tilde\psi-\psi)$. We can write $U=\sum_{i<d}\pi_{i+1}\Delta_ih_i^*(X_{\leq i})$ with $h_i^*(X_{\leq i})=a^\top(M_i-\tilde M_i)/\pi_{i+1}$. Approximating the square-integrable $h_i^*$ by bounded functions shows that $U$ lies in the $L^2$ closure of $\mathcal S$. The Cauchy--Schwarz inequality therefore gives $\sup_{s\in\mathcal S:\,\E(s^2)\leq1}\{a^\top b(s)\}^2=\E(U^2)=a^\top(\tilde\Omega-\Omega)a$, and dividing by $a^\top\tilde\Omega a$ yields the asserted identity.

By the Rayleigh quotient characterization, the minimum of $a^\top\Omega a/(a^\top\tilde\Omega a)$ over nonzero $a$ is the smallest eigenvalue of $\tilde\Omega^{-1/2}\Omega\tilde\Omega^{-1/2}$. As $0<\Omega\leq\tilde\Omega$, these eigenvalues $\kappa_i$ lie in $(0,1]$ and satisfy $\prod_i\kappa_i=\rho$, so $\min_i\kappa_i\geq\rho$, while $\rho\geq\Lambda(X)$ by Theorem~\ref{thm:missing}. If $\pi_{d-1}=1$, only the term $i=d-1$ can be nonzero in \eqref{eq:loss}, and $M_{d-1}-\tilde M_{d-1}$ vanishes in its first $d-1$ coordinates, so $\operatorname{rank}(\tilde\Omega-\Omega)=\operatorname{rank}(I-\tilde\Omega^{-1/2}\Omega\tilde\Omega^{-1/2})\leq1$. Hence at most one $\kappa_i$ differs from one, so $\min_i\kappa_i=\rho$ and the bound $1-\rho$ is attained.
\end{proof}

\bibliographystyle{biometrika}
\bibliography{bibliography}

@article{Anderson,
  author  = {Anderson, T. W.},
  title   = {Maximum likelihood estimates for a multivariate normal
             distribution when some observations are missing},
  journal = {J. Am. Statist. Assoc.},
  volume  = {52},
  pages   = {200--203},
  year    = {1957}
}

@article{CopasEguchi2005,
  author  = {Copas, J. and Eguchi, S.},
  title   = {Local model uncertainty and incomplete-data bias
             (with discussion)},
  journal = {J. R. Statist. Soc. B},
  volume  = {67},
  number  = {4},
  pages   = {459--513},
  year    = {2005}
}

@article{CoxSmall,
  author  = {Cox, D. R. and Small, N. J. H.},
  title   = {Testing multivariate normality},
  journal = {Biometrika},
  volume  = {65},
  number  = {2},
  pages   = {263--272},
  year    = {1978},
  doi     = {10.1093/biomet/65.2.263}
}

@article{DuanLi,
  author  = {Duan, N. and Li, K.-C.},
  title   = {Slicing regression: a link-free regression method},
  journal = {Ann. Statist.},
  volume  = {19},
  number  = {2},
  pages   = {505--530},
  year    = {1991}
}

@article{Eaton,
  author  = {Eaton, M. L.},
  title   = {A characterization of spherical distributions},
  journal = {J. Mult. Anal.},
  volume  = {20},
  number  = {2},
  pages   = {272--276},
  year    = {1986}
}

@book{LittleRubin,
  author    = {Little, R. J. A. and Rubin, D. B.},
  title     = {Statistical Analysis with Missing Data},
  edition   = {3rd},
  publisher = {Wiley},
  address   = {Hoboken, NJ},
  year      = {2019}
}

@article{NimmoSmith,
  author  = {Nimmo-Smith, I.},
  title   = {Linear regressions and sphericity},
  journal = {Biometrika},
  volume  = {66},
  number  = {2},
  pages   = {390--392},
  year    = {1979}
}

@article{Pourahmadi,
  author  = {Pourahmadi, M.},
  title   = {Joint mean-covariance models with applications to
             longitudinal data: unconstrained parameterisation},
  journal = {Biometrika},
  volume  = {86},
  number  = {3},
  pages   = {677--690},
  year    = {1999}
}

@article{RobinsRotnitzky1995,
  author  = {Robins, J. M. and Rotnitzky, A.},
  title   = {Semiparametric efficiency in multivariate regression models
             with missing data},
  journal = {J. Am. Statist. Assoc.},
  volume  = {90},
  pages   = {122--129},
  year    = {1995}
}

@article{RotnitzkyHolcroftRobins,
  author  = {Rotnitzky, A. and Holcroft, C. A. and Robins, J. M.},
  title   = {Efficiency comparisons in multivariate multiple regression
             with missing outcomes},
  journal = {J. Mult. Anal.},
  volume  = {61},
  pages   = {102--128},
  year    = {1997}
}

@book{Tsiatis,
  author    = {Tsiatis, A. A.},
  title     = {Semiparametric Theory and Missing Data},
  publisher = {Springer},
  address   = {New York},
  year      = {2006}
}

@article{Wilks,
  author  = {Wilks, S. S.},
  title   = {Certain generalizations in the analysis of variance},
  journal = {Biometrika},
  volume  = {24},
  number  = {3/4},
  pages   = {471--494},
  year    = {1932}
}

\end{document}